\documentclass[11pt,a4paper]{article}
\usepackage[T1]{fontenc}
\usepackage{lmodern}
\usepackage[hmargin=1in,vmargin=24mm]{geometry}
\usepackage{amsmath,amssymb,amsthm,mathtools}
\usepackage{graphicx,xcolor,tikz}
\usepackage{microtype}
\usepackage{hyperref}
\hypersetup{colorlinks=true,linkcolor=black,citecolor=black,urlcolor=black,
 pdftitle={Tile Laplacians under mutual local derivability},
 pdfauthor={Bing He and Yongjin Li},
 pdfsubject={Spectral theory of graph Laplacians on planar tilings},
 pdfkeywords={Polygonal tilings, mutual local derivability, graph Laplacians, compactly supported eigenfunctions, integrated density of states}}
\theoremstyle{plain}
\newtheorem{theorem}{Theorem}
\newtheorem{lemma}{Lemma}[section]
\newtheorem{corollary}[lemma]{Corollary}
\newcommand{\R}{\mathbb R}
\newcommand{\Z}{\mathbb Z}
\newcommand{\T}{\mathcal T}
\newcommand{\Q}{\mathcal Q}
\newcommand{\PP}{\mathcal P}
\newcommand{\K}{\mathcal K}
\newcommand{\F}{\mathcal F}
\newcommand{\dist}{\operatorname{dist}}
\newcommand{\Lip}{\operatorname{Lip}}
\newcommand{\doiurl}[1]{\unskip\space\href{https://doi.org/#1}{\small https://doi.org/#1}}

\title{Tile Laplacians under mutual local derivability}
\author{Bing He\textsuperscript{1} \qquad Yongjin Li\textsuperscript{2}}
\date{}

\begin{document}
\raggedbottom
\maketitle
\vspace{-2em}
\begin{center}
\small
\textsuperscript{1}Department of Mathematics, Guangdong University of Education,\\
Guangzhou, Guangdong 510303, P.~R.~China\\[0.4em]
\textsuperscript{2}School of Mathematics, Sun Yat-sen University,\\
Guangzhou 510275, P.~R.~China\\[0.4em]
Email (Yongjin Li): \href{mailto:stslyj@mail.sysu.edu.cn}{\nolinkurl{stslyj@mail.sysu.edu.cn}}\\[0.4em]
Both authors contributed equally to this work.
\end{center}

\begin{abstract}
Every polygonal tiling of the plane has a mutually locally derivable representative whose unweighted tile Laplacian has no nonzero compactly supported eigenfunction at any energy. This answers both parts of Question~8.4 of Damanik, Embree, Fillman and Mei. The representative is locally finite and consists of convex polygons meeting face to face. We use exact matching of whole tiles by translation and allow the input tiles to accumulate. The construction extends to compact tiles with dense interiors. A plane forest determines a family of doubly infinite paths. After reduction modulo two, a finitely supported eigenfunction would yield a nonzero vector of finite support on one path, periodic under iteration of the induced operator. Partial summation preserves periodicity and strictly shortens the support interval, contradicting minimality. For tilings of finite local complexity under translations, a second construction realizes the incidence structure of any prescribed doubly periodic face-to-face tiling by convex polygons throughout the translation hull. In each such class one can obtain purely absolutely continuous spectrum or arbitrarily many jumps of the integrated density of states. One can also prescribe a common rational mass in $[0,1/6]$ at energies $3$ and $5$. For face-to-face tilings by convex polygons with bounded diameters and inradii bounded away from zero, the support width of a finitely supported eigenfunction bounds the algebraic degree of its eigenvalue.
\end{abstract}



\section{Introduction}\label{sec:intro}
At an eightfold star of the Ammann--Beenker tiling, put alternating
values $+1,-1$ on the eight central rhombi and zero elsewhere.
Each rhombus has four neighbours, two of which carry the opposite
sign. At every exterior tile the contributions cancel. For the
positive tile Laplacian this gives an eigenfunction at energy $6$.
Alternating signs on the surrounding ring of eight squares give
another at energy $4$. These configurations recur with positive
frequency. Damanik, Embree, Fillman and Mei
\cite[Theorem~7.2 and Figs.~21--22]{defm} proved that the
integrated density of states (IDS) jumps at both energies.

Can one change the tiles so that the original star is still locally
recognizable, yet both eigenfunctions disappear? More generally,
Question~8.4 of \cite{defm} asks whether a mutually locally derivable
tiling can remove a given locally supported eigenfunction, and whether
one choice of tiling can remove all of them. We give an affirmative
answer to both questions.

Klassert, Lenz and Stollmann \cite[Remarks~2.4(2)]{kls} describe
how replacing a tile by nine tiles can introduce a locally supported
eigenfunction. To check such a construction one need only examine
the support and its neighbours. Removal poses a different difficulty.
Even if one rules out every known configuration, cancellations could
still occur on supports of arbitrarily large diameter. Our argument
starts from a hypothetical finite support of any size and produces
a strictly shorter interval on a doubly infinite path.

\subsection{Local derivability and the tile Laplacian}
We follow the whole-tile convention of \cite[Definition~2.1]{defm}.
A tiling $\T$ is a countable cover of $\R^2$ by compact sets with
pairwise disjoint interiors. Each tile is the closure of its nonempty
interior. Tiles may be coloured. In particular, we allow all the
polygonal tilings of \cite[Definition~2.2]{defm}. A tiling is locally
finite if every compact set meets only finitely many tiles.

For $D\subseteq\R^2$ let $\T[D]$ consist of all whole tiles meeting
$D$. Write $\T-x$ for translation by $-x$ and $B_s(x)$ for the open
disk of radius $s>0$ about $x$. Set
\[
 \T_s(x)=(\T-x)[B_s(0)],\ \T_0(x)=(\T-x)[\{0\}].
\]
A tiling $\Q$ is locally derivable from $\T$ with radius $R>0$ if
\begin{equation}\label{eq:ld}
 \T_R(x)=\T_R(y)\ \Longrightarrow\ \Q_0(x)=\Q_0(y)
 \ (x,y\in\R^2).
\end{equation}
The tilings are mutually locally derivable (MLD) if this holds in
both directions, possibly with different radii. Equality is exact
and includes colours. A bounded window may contain infinitely many
tiles. In particular, \eqref{eq:ld} imposes no requirement of finite
precision or finite storage. For a general treatment of local
derivability of patterns see Nagai \cite{nagai}.

In a face-to-face polygonal tiling two distinct tiles meet, if at all,
in a common vertex or a full side of each. The tile graph has one
vertex per tile. Two vertices $v,w$ are adjacent, written $v\sim w$,
if and only if their tiles share a side. Thus every contact of positive
length counts once. On complex functions $u$ on the
vertices we use the positive Laplacian
\[
 (\Delta u)(v)=\sum_{w\sim v}\bigl(u(v)-u(w)\bigr).
\]
With the sign in \cite[Eq.~(2.1)]{defm} the energies are negated.
For bounded degrees this operator is bounded and self-adjoint
on $\ell^2(V)$, where $V$ is the vertex set with counting measure. On a locally finite
tiling, compact support in the plane is equivalent to finite support
on the graph.

\begin{theorem}\label{th:all}
For every tiling $\T$ and every $\varepsilon>0$ there is a locally
finite, uncoloured, face-to-face tiling $\Q$ by convex polygons, MLD
with $\T$, whose tile Laplacian has no nonzero finitely supported
eigenfunction at any energy. Its graph is connected, with degrees
between three and six. The tile diameters and both radii of local
derivation may all be taken less than $\varepsilon$.
\end{theorem}

The same $\Q$ works for all energies. The conclusion concerns
finite support and leaves open the possibility of eigenfunctions
of infinite support in $\ell^2$. No Laplacian on the input is needed. In Sect.~\ref{sec:forest} we construct a locally
finite triangulation and a forest in its edge graph. The forest and
its complementary dual determine disjoint doubly infinite paths.
We pair the triangles of the barycentric subdivision and tile each
pair with eight convex polygons. A hexagon in each pair records a
window of the input without affecting any adjacency. In
Sect.~\ref{sec:eight} a change of basis modulo two separates the
paths, and partial summation along a path completes the proof.

\subsection{Finite local complexity and the translation hull}
Choose an interior point of each tile, its puncture, by a rule depending
only on the tile and commuting with translations. A tiling has
\emph{finite local complexity} (FLC) under translations if there are
finitely many tile types up to translation and, for each $s>0$,
finitely many windows $\T_s(x)$ centred at punctures. Such a tiling
is locally finite, since its punctures are uniformly separated and
its tiles have bounded diameter. The translation hull $\Omega_{\T}$
is the orbit closure for local matching. Convergence means agreement
on growing disks after translations tending to zero. We call a
tiling repetitive if every radius-$s$ window occurs with its centre
in every disk of some radius $R(s)$. It is linearly repetitive if
$R(s)=O(s)$ for $s\ge1$.

For the IDS we take the tiles with punctures in a half-open square of
side $L$. We count eigenvalues at most $E$, with multiplicities, and
divide by the number of tiles. We use the principal compression of
$\Delta$, retaining the full degrees, or the Laplacian of the induced
subgraph. The next theorem gives the same limit $N(E)$ for both
choices. Let $\nu$ denote the corresponding probability measure, so
$\nu\{E\}=N(E)-\lim_{s\to E^-}N(s)$. Normalization per tile matters
because local derivation can change the density of tiles per unit area.

\begin{theorem}\label{th:periodic}
Let $\T$ have FLC. Let $\PP$ be any locally finite doubly periodic
face-to-face tiling of the plane by convex polygons. There is an
uncoloured face-to-face tiling $\Q$ by convex polygons, of FLC and
MLD with $\T$, with the following properties.
\begin{enumerate}
\item Every tiling in $\Omega_{\Q}$ has the same vertex, edge and face
incidences as $\PP$. More precisely, after a common rescaling of $\PP$,
each is its image by a piecewise affine homeomorphism $G$ which takes
sides to straight sides. Given $\varepsilon>0$, one may require
$\Lip(G-\mathrm{id})<\varepsilon$ throughout the hull, where
$\Lip$ denotes the Lipschitz constant.
\item The local rules induce inverse translation-equivariant
homeomorphisms of the hulls. Repetitivity and linear repetitivity
are preserved.
\item The tile Laplacians on $\Omega_{\Q}$ are unitarily equivalent to
$\Delta_{\PP}$. Their IDS per tile agrees
with that of $\PP$. Convergence in squares of side $L\ge2$ is uniform
in energy, position and hull member, with error $O(L^{-1}\log L)$.
\end{enumerate}
\end{theorem}

The tiling $\Q$ has exactly the translation periods of $\T$ by
\eqref{eq:ld} in both directions. Its abstract graph, however, has
the symmetries of the prescribed periodic graph. In particular, taking
the square grid or dividing each square by the same diagonal gives
the square or honeycomb graph, respectively. Both have purely
absolutely continuous spectrum. In the Ammann--Beenker example,
the jumps at $4$ and $6$ therefore disappear along with all other
atoms. The same construction applies to the Penrose tilings
in \cite{defm}.
The choice of graph also matters in spectral computations, as
illustrated by the three Penrose--Robinson models of Colbrook,
Embree and Fillman \cite[Sect.~6]{cef}.

The relation between jumps of the IDS and finitely supported
eigenfunctions is studied in \cite{kls,lv}. For the representatives
in Theorem~\ref{th:periodic} the counting argument requires no
assumption on patch frequencies. By changing the periodic graph we
can control the size and number of jumps within a single MLD class.

\begin{theorem}\label{th:jumps}
In every MLD class of plane tilings of translational FLC the
following choices are possible, using uncoloured face-to-face tilings
by triangles and the unweighted Laplacian.
\begin{enumerate}
\item For every rational $h\in[0,1/6]$ there is a representative with
$\nu\{3\}=\nu\{5\}=h$.
\item For every $n\ge1$ there is a representative with exactly
$2(2^n-1)$ jumps. Write $P(E)=E(5-E)$ and let $P^{\circ j}$ be its
$j$th iterate, with $P^{\circ 0}$ the identity. For $0\le j<n$ each solution of
$P^{\circ j}(E)\in\{3,5\}$ has mass $1/(6\cdot3^j)$. The remaining
measure is absolutely continuous and has mass $(2/3)^n$.
Among these atoms precisely those with $P^{\circ j}(E)=3$ and
$j<n-1$ are isolated points of the spectrum.
\end{enumerate}
Both assertions hold on the entire hull of the chosen representative.
\end{theorem}

Even within a single linearly repetitive MLD class there is no
common bound on the number of jumps, although every tile in these
examples has degree three. Question~8.5
of \cite{defm} asks about a \emph{given} tiling. Theorem~\ref{th:jumps}
varies the tiling. Section~\ref{sec:width} gives a necessary condition on a
fixed face-to-face tiling by convex polygons of FLC. Infinitely many
distinct eigenvalues with finitely supported eigenfunctions would
require supports of unbounded width.

\section{A triangulation and a plane forest}\label{sec:forest}
\subsection{Choice of a locally finite set of points}\label{sec:mesh}

We first construct a triangulation which can be read from the given
tiling even when infinitely many tiles meet a bounded disk. At this
stage we do not require that the triangulation determine the tiling.

\begin{lemma}\label{lem:sites}
Every tiling $\T$ admits a locally finite face-to-face triangulation
$\K$ of the plane in which each triangle has diameter less than one.
For every $s>0$ the window $\K_s(x)$ is determined by
$\T_{s+5/2}(x)$. If $\T$ has finite local complexity under translations,
so does $\K$.
\end{lemma}

\begin{proof}
In the interior of each tile choose finitely many points whose open
disks of radius $1/4$ cover the tile. This is possible by compactness,
since the interior is dense in the tile. Make the choice once for each
translation type and translate it with the tile. There is no ambiguity,
since a nonempty compact set has no nonzero translation period.

Call the points so obtained candidates. Give a candidate $c$ in a
tile $P$ the weight $\dist(c,\R^2\setminus P)$. For any $\eta>0$,
only finitely many candidates of weight at least $\eta$ lie in a
given bounded set. Indeed, choose one such candidate from each tile
represented there. The open disks of radius $\eta$ about these points
are disjoint and lie in a bounded set. Thus only finitely many tiles
are represented, and each contributes finitely many candidates.

Every open disk of radius $1/2$ contains a candidate of greatest
weight. It contains at least one candidate by the covering property,
and only finitely many have weight at least that of this candidate.
Select all candidates which have greatest weight in some such disk,
allowing ties. Write $\Lambda$ for the set of selected points.
Every open disk of radius $1/2$ meets $\Lambda$.

To prove local finiteness, fix a compact set $K$. The centres of the
disks in which points of $K$ are selected lie in the closed
$1/2$-neighbourhood of $K$. Cover this neighbourhood by finitely
many open disks of radius $1/4$. For each centre of the cover choose
a candidate at distance less than $1/4$ from it. Each disk witnessing
the selection of a point in $K$ contains at least one of these
candidates. Their least weight is positive and bounds the weights
of the selected points in $K$ from below. The finiteness assertion
above now applies.

Every open disk of radius $1/2$ containing a candidate in $B_s(x)$
lies in $B_{s+1}(x)$. Since a window supplies whole tiles, it gives
both the candidates in the window and their weights. Hence
$\T_{s+1}(x)$ determines $\Lambda\cap B_s(x)$ relative to $x$.

For $c\in\Lambda$ take the intersection of the half-planes
\[
 |z-c|\le |z-e|,\ e\in\Lambda,\ 0<|e-c|<1.
\]
There are only finitely many of them, and $c$ is interior to their
intersection. Each point on the circle of radius $1/2$ about $c$
has a site strictly closer than $c$, necessarily at distance less
than one from $c$. Thus the intersection misses the circle and,
by convexity, lies in $B_{1/2}(c)$. A site at distance at least one from $c$ is
farther from every point in this disk than $c$ is.
It is therefore the full closed Voronoi cell of $c$.

Nearest sites exist by local finiteness and the covering property.
The cells thus cover the plane and are locally finite, since a cell
meeting a compact set has its site within $1/2$ of that set.
Two cells which meet have as their intersection the face cut out
of each by the same perpendicular bisector. Joining each site to the
vertices of its cell gives a face-to-face triangulation $\K$.
Each triangle lies in an open disk of radius $1/2$, so its diameter
is less than one.

The cells meeting $B_s(x)$ have their sites in $B_{s+1/2}(x)$.
Their entire geometry is determined by the sites in $B_{s+3/2}(x)$,
hence by $\T_{s+5/2}(x)$.

Finally, suppose $\T$ has finite local complexity and let $D$ bound
its tile diameters. For any triangle puncture $y$ choose a puncture
$x$ of an input tile containing $y$. Then $|x-y|\le D$. The input
window of radius $D+s+3$ at $x$ determines all triangle punctures
within distance $D$ of $x$ and their windows of radius $s$.
There are finitely many such input windows up to translation, and
each gives a finite list. This proves finite local complexity of $\K$.
\end{proof}

\subsection{The forest and its complementary dual}\label{sec:trees}
In the triangulation $\K$ let each vertex choose the neighbour of
greatest vertical coordinate, with ties decided by greatest horizontal
coordinate. Let $\F$ be the spanning subgraph of the chosen edges.
For an edge $e$ denote its midpoint by $m_e$, and for a triangle $T$
denote its centroid by $c_T$. Form the complementary dual $\F^*$ by
joining neighbouring centroids through $m_e$ just when $e$ is unchosen.

\begin{lemma}\label{lem:forest}
The graph $\F$ is a forest. Every component of either $\F$ or $\F^*$
is unbounded.
\end{lemma}
\begin{proof}
Each vertex has a strictly higher neighbour since its incident triangles
cover a neighbourhood. Following the choices gives infinitely many
different vertices. On an undirected cycle each edge would need a
choosing endpoint. The numbers of edges and vertices are equal, so
every vertex on the cycle would choose along it. Iteration would then
repeat a vertex.

A finite component of the complementary dual would give a finite family
of triangles whose boundary edges all belong to $\F$. This boundary is
nonempty, since the triangle adjacency graph is infinite and connected.
For connectivity one joins interior points by a polygonal path avoiding
vertices and crossing sides transversely. Local finiteness permits a small
perturbation on a compact neighbourhood of the path. At each boundary
vertex the incident triangles in cyclic order switch an even number
of times between the family and its complement. The nonempty finite
boundary graph therefore has all degrees even and contains a cycle,
a contradiction. Local finiteness turns infinitude into unboundedness
for both graphs.
\end{proof}

\subsection{Pairing the flags}
A flag $(v,e,T)$ consists of a triangle, one of its edges and one
endpoint of that edge. Identify the flag with the triangle $v m_e c_T$
of the barycentric subdivision. Give the original vertices label zero,
the centroids label one, and the midpoints label zero on chosen edges
and one on the others. Affine interpolation on the flags defines a
continuous function $f$. In each flag exactly one side has equal
endpoint labels. We call the two flags sharing this side a \emph{geometric pair}. The other two
sides are crossed by the level $f=1/2$. We orient this level with
$f<1/2$ on the left.

\begin{lemma}\label{lem:lines}
Each component of $f=1/2$ is a properly embedded double ray,
that is, a doubly infinite simple path meeting each compact set in
only finitely many segments. On each
of these curves the signs of the flags, given by
$\operatorname{sgn}\det(m_e-v,c_T-v)$, alternate.
\end{lemma}
\begin{proof}
The segments joining the midpoints of the crossed sides form a locally
finite embedded graph of degree two. A component is a simple
polygonal circle or a path indexed by $\Z$. Inside a circle choose a
point off the level in the interior of a flag. If $f<1/2$ there, join
it in the flag to a zero vertex. This segment and the entire component
of the subdivided forest at the vertex stay below the level. By the
Jordan curve theorem the component is bounded, contrary to
Lemma~\ref{lem:forest}. For $f>1/2$ use the complementary dual.
Local finiteness gives properness. The orientations agree across each
crossed side because its zero endpoint is the same for both flags.
Across any side two of the ordered vertices (vertex, midpoint, centroid)
stay fixed and the third changes half-planes. Thus the sign changes.
\end{proof}

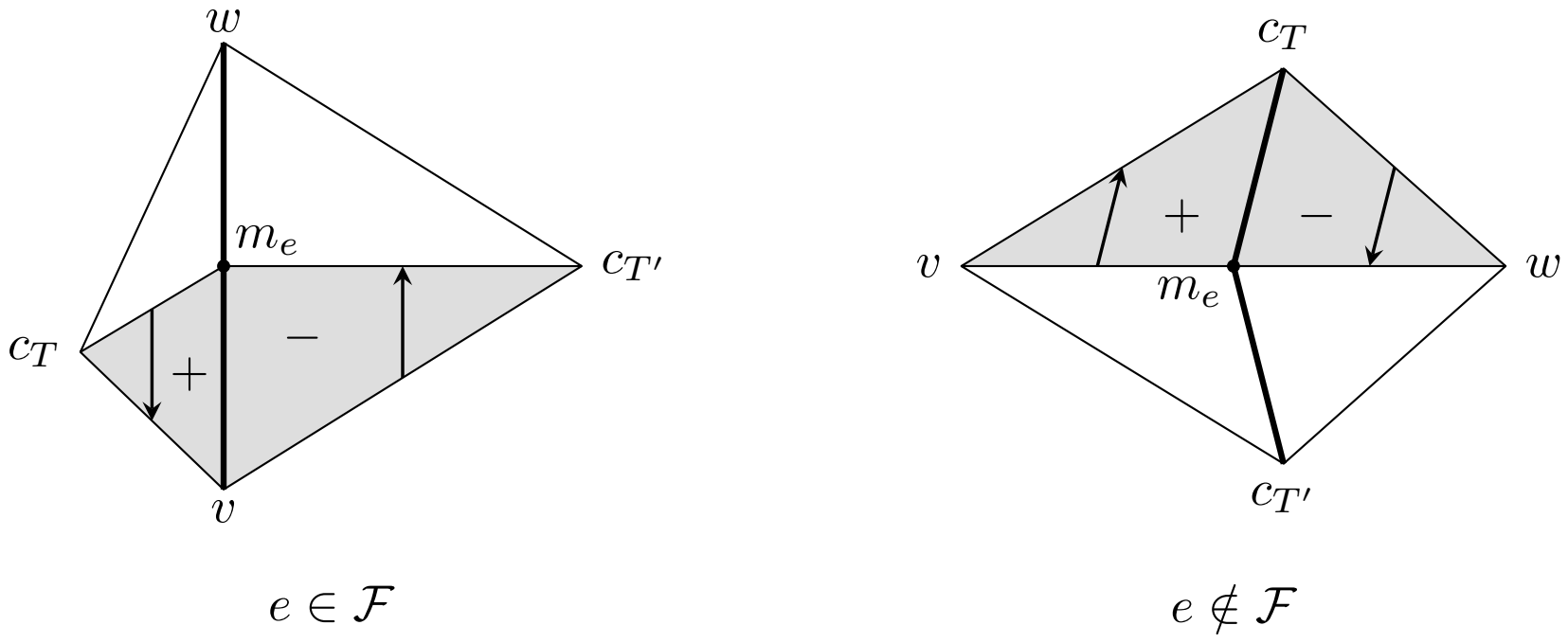
\begin{figure}[tb]
\centering
\begin{tikzpicture}[x=1cm,y=1cm,font=\small,line join=round,
  levelsegment/.style={line width=0.65pt,->,>=stealth}]
\begin{scope}
\coordinate (V) at (0,-1.56); \coordinate (W) at (0,1.56);
\coordinate (U) at (-1,-0.60); \coordinate (D) at (2.5,0);
\coordinate (M) at (0,0);
\fill[black!13] (M)--(U)--(V)--(D)--cycle;
\draw (V)--(U)--(W)--(D)--cycle (U)--(M)--(D);
\draw[very thick] (V)--(W);
\draw[levelsegment] (-0.5,-0.30)--(-0.5,-1.08);
\draw[levelsegment] (1.25,-0.78)--(1.25,0);
\node[inner sep=0pt] at (-0.238,-0.754) {$+$};
\node at (0.55,-0.50) {$-$};
\fill (M) circle (1.3pt);
\node[above right,inner sep=2pt] at (M) {$m_e$};
\node[below,inner sep=2pt] at (V) {$v$};
\node[above,inner sep=2pt] at (W) {$w$};
\node[left] at (U) {$c_T$};
\node[right] at (D) {$c_{T'}$};
\node at (0.75,-2.36) {$e\in\F$};
\end{scope}
\begin{scope}[xshift=7.05cm]
\coordinate (V) at (-1.9,0); \coordinate (W) at (1.9,0);
\coordinate (U) at (0.35,1.38); \coordinate (D) at (0.35,-1.38);
\coordinate (M) at (0,0);
\fill[black!13] (V)--(U)--(W)--cycle;
\draw (V)--(U)--(W)--(D)--cycle (V)--(W);
\draw[very thick] (U)--(M)--(D);
\draw[levelsegment] (-0.95,0)--(-0.775,0.69);
\draw[levelsegment] (1.125,0.69)--(0.95,0);
\node at (-0.36,0.35) {$+$};
\node at (0.58,0.35) {$-$};
\fill (M) circle (1.3pt);
\node[below left,inner sep=2pt] at (M) {$m_e$};
\node[left] at (V) {$v$};\node[right] at (W) {$w$};
\node[above] at (U) {$c_T$};\node[below] at (D) {$c_{T'}$};
\node at (0,-2.36) {$e\notin\F$};
\end{scope}
\end{tikzpicture}
\caption{The four flags at the midpoint of $e=[v,w]$, with incident
triangles $T$ and $T'$. The shaded flags share a side on which $f$ is
constant. The heavy segments belong to the forest (left) or its
complementary dual (right). The arrows follow the level $f=1/2$
with $f<1/2$ on the left}
\label{fig:flags}
\end{figure}

Let $A=m_e$ and let $B$ be the other endpoint of the common side.
Write $P,Q$ for the opposite vertices of the positive and negative
flags, respectively. In Fig.~\ref{fig:flags} the four points $(A,B,P,Q)$
are $(m_e,v,c_T,c_{T'})$ on the left and $(m_e,c_T,v,w)$ on the right.
Although $m_e$ bisects $vw$, the two centroids and $m_e$ need
not be collinear.

In either case the oriented level crosses the positive flag from
$AP$ to $PB$ and the negative flag from $BQ$ to $QA$. Indeed, in
the ordered triangle (vertex, midpoint, centroid) the labels at the
first and last vertices are zero and one. The level therefore leaves
a positive flag through the side joining these two vertices and
enters a negative flag through that side.

After a change of basis we shall pair each positive flag with its
successor along the level, across a different side.

\section{Excluding finitely supported eigenfunctions}\label{sec:eight}
We replace the common side $AB$ of a pair of flags by a broken line
with two bends. Its height records the input near $A$. The four outer
sides are left intact. Their incidences determine how the Laplacian couples adjacent pairs.

\subsection{A subdivision into eight polygons}
\begin{figure}[tb]
\centering
\begin{tikzpicture}[x=0.665cm,y=0.665cm,line join=round,font=\small]
\coordinate (A) at (0,0); \coordinate (P) at (5,-4);
\coordinate (B) at (13,0); \coordinate (Q) at (0,10);
\coordinate (C) at (2,1); \coordinate (D) at (3,2);
\coordinate (E) at (3,5); \coordinate (F) at (6,3);
\coordinate (G) at (10,1); \coordinate (I) at (8,1);
\coordinate (K) at (4,0.2); \coordinate (H) at (8,0.2);
\fill[black!16] (K)--(H)--(I)--(F)--(E)--(D)--cycle;
\draw[semithick] (A)--(P)--(B)--(Q)--cycle;
\draw (B)--(H)--(K)--(A)--(C)--(D)--(E)--(Q)
(K)--(D) (K)--(C) (E)--(F)--(G)--(B)
(H)--(I)--(G) (I)--(F);
\foreach \p in {A,B,C,D,E,F,G,H,I,K,P,Q}{\fill (\p) circle (0.78pt);}
\foreach \p/\a in {A/below left,B/below right,Q/above,P/below,C/above left,D/left,E/above right,F/above right,K/below,H/below,G/above right}
\node[\a,inner sep=1.5pt,font=\scriptsize] at (\p) {$\p$};
\node[font=\scriptsize] at (7.53,1.04) {$I$};
\foreach \x/\y/\i in {5.9/-1.6/0,3/1.06/1,5.4/4.53/2,1.16/4.6/3,9.37/.55/4,4.77/2.1/5,1.98/.43/6,8.05/1.56/7}
\node[inner sep=0pt,font=\scriptsize\sffamily\bfseries] at (\x,\y) {\i};
\end{tikzpicture}
\caption{The shaded pair on the left of Fig.~\ref{fig:flags}, in affine coordinates,
with $P=(5,-4)$ and $h=1/5$. The common side $AB$ has been
replaced by $AKHB$. The corner areas of the shaded hexagon, tile 5,
determine the affine coordinates and the height $h$}
\label{fig:eight}
\end{figure}
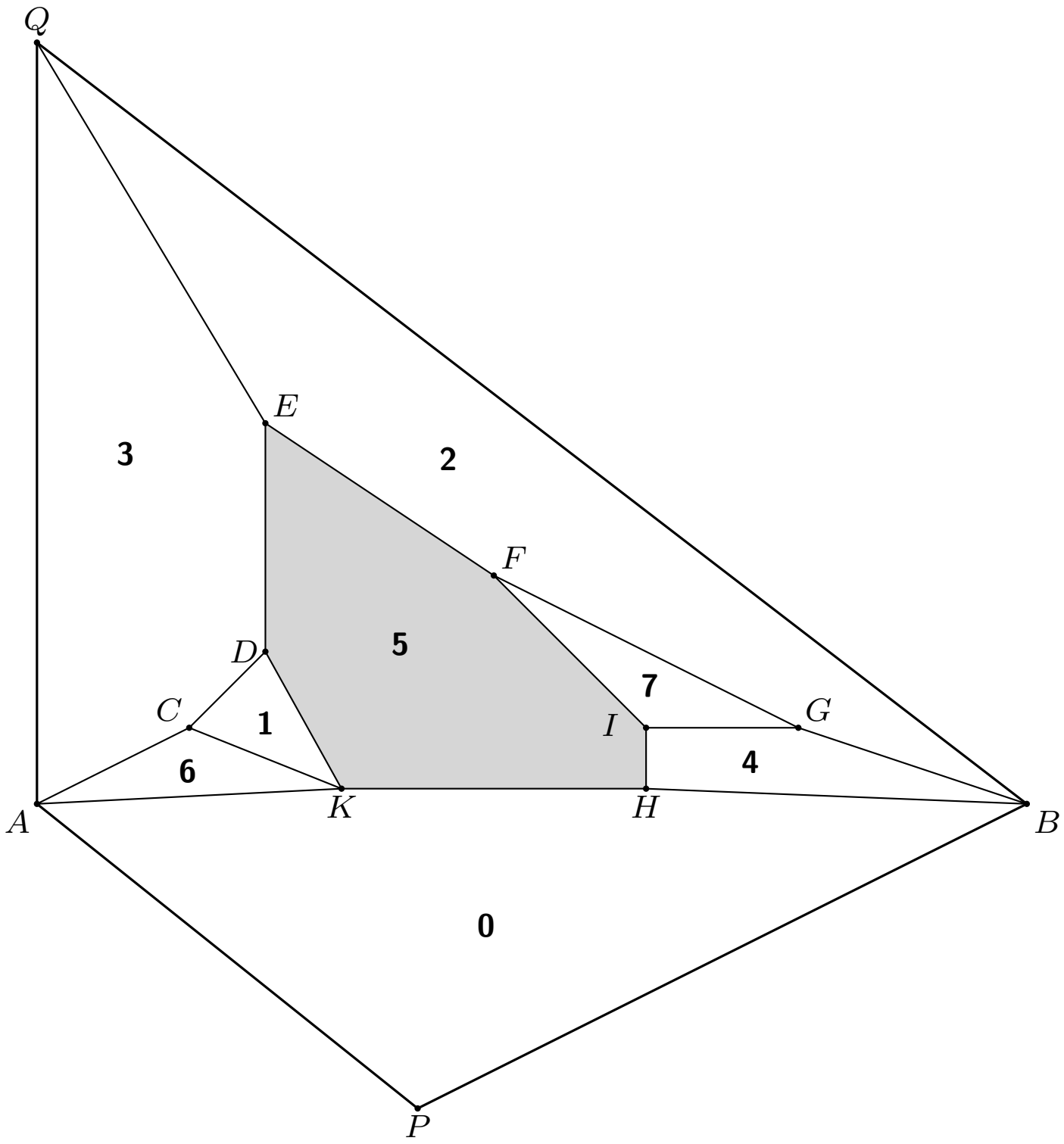

Take affine coordinates in which
\[
 A=(0,0),\ B=(13,0),\ Q=(0,10),\ P=(p,-r).
\]
Here $r>0$ since the flags lie on opposite sides of $AB$. When
$e\notin\F$, $A$ bisects $PQ$, so $P=(0,-10)$. Put
\begin{equation}\label{eq:height}
 K=(4,h),\ H=(8,h),\ 0<h<\min\left\{\frac14,\frac{r}{13+|p|}\right\}.
\end{equation}
The remaining points are given by
\[
 C=(2,1),\ D=(3,2),\ E=(3,5),\ F=(6,3),\ G=(10,1),\ I=(8,1).
\]
Reading from left to right along the two rows, the boundary
cycles of polygons $0$ through $7$ are as follows (Fig.~\ref{fig:eight}).
\begin{equation}\label{eq:circuits}
\begin{array}{llll}
 APBHK & KDC & BQEFG & QACDE\\
 BGIH & KHIFED & AKC & FIG
\end{array}
\end{equation}

\begin{lemma}\label{lem:poly}
The eight polygons tile the pair face to face. They are convex and
have no straight angles. The hexagon alone determines the affine
coordinates and $h$.
\end{lemma}
\begin{proof}
Polygon 0 is the union of $APB$ and the trapezoid $ABHK$.
At $A$ and $B$ the turns have determinants $4r+ph$ and
$5r+(13-p)h$, both positive by \eqref{eq:height}.
For polygon 2 the successive slopes of $QEFGB$ are
$-5/3,-2/3,-1/2,-1/3$, strictly increasing.
For polygon 3 the slopes $dx/dy$ along $ACDEQ$ are
$2,1,0,-3/5$, strictly decreasing. Polygon 4 lies between the
segment $HB$ and the concave chain $IGB$, with $HI$ vertical.
Polygons 1, 6 and 7 are triangles with signed double areas
$3-h,4-2h,4$, respectively.

The hexagon is simple. Its chains $KDE$ and $KHIFE$ are monotone
in height and meet only at their ends, as is seen from the abscissae.
At $K,H,I,F,E,D$ the signed double areas of the corner triangles are
\[
 4(2-h),\ 4(1-h),\ 2(1-h),\ 2,\ 9,\ 3 .
\]
All are positive. In physical coordinates their absolute values are
multiplied by a common factor. In increasing order the corners are
$I,F,D,H,K,E$. We can therefore identify the noncollinear points
$I,F,E$ even after reflection. This fixes the chart, and the ordinate
of $H$ gives $h$.

Each inner side in \eqref{eq:circuits} occurs twice with opposite
orientations. The sum of the oriented boundaries is $APBQA$.
By additivity of winding numbers, every point off the edges is
covered once inside this simple circuit and never outside. Taking
closures gives the entire pair. Along the relative interior of each
inner side the two incident polygons fill a neighbourhood, so no
third polygon can end there. The four outer sides match those of
neighbouring pairs in full. This also covers the case where the outer
circuit has a straight angle at $A$.
\end{proof}

For later use, write $ij$ for an internal side separating tiles
$i$ and $j$. Reading \eqref{eq:circuits} gives the fifteen sides
\[
 04,\ 05,\ 06,\ 13,\ 15,\ 16,\ 23,\ 24,\ 25,\ 27,\ 35,\ 36,\ 45,\ 47,\ 57 .
\]
The outer sides $AP,PB,BQ,QA$ belong to tiles $0,0,2,3$, respectively.
Across the two crossed sides of any flag lie distinct flags of the
opposite sign. These belong to different geometric pairs, since the
two members of a pair have opposite signs. In particular, tile $0$
has two distinct exterior neighbours. The full degrees in order are
$5,3,5,5,4,6,3,3$.

\subsection{The two local rules}\label{sec:code}
Each pair is contained in $B_{1/2}(A)$ in the original plane.
Indeed its vertices are the midpoint $A$ of a mesh edge, endpoints
of that edge or centroids of incident triangles. The endpoints are
less than $1/2$ from $A$. An opposite vertex is less than one from
$A$, whence the centroid is less than $1/3$ from $A$.

For the given tiling the triples
\[
                     (p,r,\T_1(A))
\]
form a countable set, since there are only countably many pairs.
Assign a different rational height satisfying \eqref{eq:height} to
each distinct triple. This can be done successively, since every
allowed interval is open and nonempty. Fix this assignment on the translation orbit of $\T$. Since
the height determines the entire triple, decoding requires no prior
knowledge of $p$ or $r$, even when the window contains infinitely many
tiles.

To determine the output at $x$, take the original flags containing
$x$ and complete their pairs. This finds all the required pairs
since the replacement leaves their unions fixed. Each underlying
triangle containing $x$ has all its vertices in $B_1(x)$. We thus
see the full stars at both endpoints of each relevant edge in
$\K_1(x)$, and know the forest choices and the paired flags.
All required records lie in $\T_{3/2}(x)$. Lemma~\ref{lem:sites}
therefore gives forward radius $7/2$.

Conversely, a pair containing $x$ lies in $B_1(x)$, since the
pair lies in $B_{1/2}(A)$. Its hexagon, the only six-sided tile in
the pair, is visible in $\Q_1(x)$. Take any hexagon in this window whose recovered midpoint $A$
satisfies $|A-x|<1/2$. Its height determines $\T_1(A)$. Translating
this record back to $A$ and retaining the tiles containing $x$ gives
exactly $\T[\{x\}]$. This holds for every such choice of hexagon.

The new tiling is locally finite and its tile diameters are less than
one. Its graph is connected by the same transverse path argument as
in Lemma~\ref{lem:forest}. To make both radii and the diameters less
than $\varepsilon$, apply the construction to a dilation of the input
by a factor greater than $7/(2\varepsilon)$ and undo the dilation.
It remains to prove the spectral assertion.

\subsection{Finite support on a double ray}\label{sec:algebra}

\begin{proof}[Completion of the proof of Theorem~\ref{th:all}]
Suppose that a nonzero complex eigenfunction is supported in a
finite set $S$. Each of its iterates under $\Delta$ is supported
in $S$ as well. This observation lets us eliminate the energy
before passing to characteristic two.

Regard the values of a function $u$ on $S$ as unknowns and extend
$u$ by zero. The homogeneous equations
\[
 (\Delta^k u)(v)=0\ (v\notin S,\ k\ge0)
\]
have integer coefficients and a nonzero complex solution. Their rows
belong to $\mathbb Q^S$, so a finite subset spans all the rows over
$\mathbb Q$. Elimination on this subset gives a nonzero rational
solution of the entire system. Clearing denominators and dividing
out the common factors gives an integer solution with an odd entry.
Reducing it modulo two yields a nonzero vector over the field
$\mathbb F_2$ of two elements, all of whose iterates are supported in
the same set $S$.

Work now over $\mathbb F_2$. Let $M$ be the principal block of
$\Delta$ on a geometric pair, with the full degrees on the diagonal,
in the order of Fig.~\ref{fig:eight}. We want to separate tile $0$
from its internal neighbours $4,5,6$ while fixing the coordinates
$0,2,3$ involved in external contacts. With $e_0,\ldots,e_7$ the
coordinate vectors and $I$ the identity matrix, put
\[
 w=e_1+e_4+e_5+e_6,\ U=I+ww^{\mathsf T}.
\]
Including $e_1$ makes $w^{\mathsf T}w=0$, so $U^2=I$. The list of
internal sides gives $Mw=e_0+e_1+e_3+e_4$ and $w^{\mathsf T}Mw=0$. Thus
$UMU=M+w(Mw)^{\mathsf T}+(Mw)w^{\mathsf T}$, or
\[
 UMU=\begin{pmatrix}1&1\\1&1\end{pmatrix}\oplus B,\ B=\begin{pmatrix}
 1&1&1&1&0&1\\
 1&1&1&0&0&0\\
 1&1&0&0&1&1\\
 1&0&0&0&0&1\\
 0&0&1&0&1&0\\
 1&0&1&1&0&1
 \end{pmatrix}.
\]
Assign the two blocks to the positive and negative flags, respectively.
Only consecutive flags along a double ray are now coupled. Number the
positive flags by $j\in\mathbb Z$ in the direction of the ray and group
each with its negative successor. This merely permutes the transformed
coordinates. Write $i_j$ for coordinate $i$ of group $j$. The
negative flag is entered through $BQ$ and left through $QA$,
so the links are $0_j$ to $2_j$ and $3_j$ to $0_{j+1}$.

On one such ray write $v_j=(x_j,y_j,u_j)$, where $u_j$ has coordinates
$2$ through $7$. The operator $H$ on this ray is given by
\[
 (Hv)_j=\bigl(x_j+y_j+u_{j,2}+u_{j-1,3},\
             x_j+y_j,\ Bu_j+x_j e_2+x_{j+1}e_3\bigr),
\]
where $e_2,e_3$ in the last block denote its first two coordinate
vectors. The geometric pairs containing tiles of $S$ form a fixed
finite family. The change of basis acts within these pairs and the
regrouping is a fixed permutation. Thus all transformed iterates
occupy a common finite set of coordinates. On a ray where the initial
vector is nonzero, all its iterates under $H$ are therefore supported
in one finite interval.

First, $H$ is injective on finitely supported vectors. Indeed, if
$Hv=0$, write $u_j=(a,b,c,d,e,f)^{\mathsf T}$. Rows $5,6,7,4$ give
successively $f=a$, $e=c$, $d=c$, $b=c$. Rows $3,2$ now give
$a=x_{j+1}$ and $c=x_j$. The first two coordinates yield $y_j=x_j$
and $x_{j+1}=x_{j-1}$. Finite support forces $v=0$.

Only finitely many vectors over $\mathbb F_2$ are supported in a
fixed finite interval. Two iterates coincide, and injectivity then
gives a nonzero vector periodic under $H$. Among all nonzero finitely
supported vectors periodic under $H$, choose one whose smallest
supporting interval $[m,n]$ has minimal length. Denote this vector
by $v$ and choose $p\ge1$ with $H^pv=v$.

Write $\sigma v=\sum_j v_j$. Summing the equations gives
$\sigma H v=A\sigma v$, where $A$ is obtained from $UMU$ by adding
one in each of the positions $(0,2),(2,0),(0,3),(3,0)$. The
diagonal already accounts for the full degrees. Write $\mathbf 1$ for the
vector of all ones. Adding columns gives the chain
\[
 e_4+e_5\ \longmapsto\ e_3+e_6\ \longmapsto\
 e_0+e_2+e_3+e_6\ \longmapsto\ \mathbf 1\ \longmapsto\ 0 .
\]
Each nonzero vector in this chain is a sum of pair indicators,
introducing one new pair at each step in the order $45,36,02,17$. Thus the four nonzero
vectors form a basis of the space $W$ of vectors constant on each
pair. The four pair indicators are mutually orthogonal and each is
orthogonal to itself. Since $\dim W=4$, we have $W=W^\perp$ for
the usual bilinear form over $\mathbb F_2$. Since $A^4 W=0$ and $A$ is symmetric,
$\operatorname{im} A^4\subset W^\perp=W$, whence $A^8=0$.
Choosing an integer $k$ with $kp\ge8$ gives
$\sigma v=\sigma H^{kp}v=A^{kp}\sigma v=0$.

Now take partial sums $q_j=\sum_{i\le j}v_i$. The vanishing total
sum makes $q$ zero outside $[m,n-1]$. For the difference operator
$(Dq)_j=q_j-q_{j-1}$ we have $Dq=v$, so $q\ne0$. The coefficients
of $H$ are independent of $j$, hence $DH=HD$. It follows that
\[
 D(H^p q-q)=H^p v-v=0.
\]
The sequence $H^p q-q$ is constant and finitely supported, hence zero.
We have found a nonzero periodic vector on a strictly shorter interval,
a contradiction.
\end{proof}

The argument also applies to symmetric odd integer edge weights
and an integer potential of constant parity. Indeed, after a scalar
shift the resulting operator reduces to the same matrix modulo two.
Only its action on finitely supported functions is needed.

\section{Realization of a periodic tiling graph}\label{sec:real}
\subsection{Rational approximation}
In this section and the next we assume that $\T$ has
translational FLC. To prove Theorem~\ref{th:periodic} we retain only
the triangulation $\K$ of Lemma~\ref{lem:sites}. The first step is
the rational approximation of edge vectors used by Sadun and
Williams \cite[Lemma~3]{sw}. Such a deformation need not commute
with translations. For the effect of shape changes on return
vectors see Perryman and Sadun \cite{ps}. We use the deformation to position
a second tiling in the original plane. A change of the initial vertex in the construction below
will add a period of the marked pattern.

Throughout this construction the vertices of a convex polygon are its
extreme points. Fix a period lattice $\Gamma$ of $\PP$. Choose one directed side
$[u,v]$ and mark its translates by a sublattice $\Gamma_0=N\Gamma$.
Take $N$ so large that no two distinct marked terminal vertices are
adjacent and no marked initial vertex is a marked terminal vertex.
The marks are used only during the construction.

\begin{lemma}\label{lem:rational}
For arbitrarily small $a>0$ there is a homeomorphism $F$ affine on
the triangles of $\K$, with $F(\K^0)\subset a\Gamma_0$, such that
$\Lip(F-\mathrm{id})$ is as small as desired. Here $\K^0$ is the vertex set. On each triangle the map is determined, up to addition of
an element of $a\Gamma_0$, by the position and type of the triangle.
\end{lemma}
\begin{proof}
Write the finitely many directed edge vectors in a basis of $\Gamma_0$.
Opposite vectors have sum zero and the three oriented vectors around
each triangle have sum zero. These are homogeneous linear equations with
integer coefficients. A basis of the solution space can be taken over
the rationals. Approximate the given solution by a rational one, keeping
all these equations. If $q$ is a common denominator, the new vectors
belong to $a\Gamma_0$ for $a=1/(mq)$ and every positive integer $m$.

Map one vertex to zero and sum the new increments along edge paths.
The sum on every finite closed path vanishes. Indeed a simple circuit
bounds finitely many triangles, and a closed walk splits into such
circuits and retracings. Extend affinely. The finitely many triangle
shapes imply that the norm of the derivative of $F-\mathrm{id}$ on each
triangle tends uniformly to zero with the approximation error. Applying
this estimate on a line segment gives the global Lipschitz bound.
If $\Lip(F-\mathrm{id})=\eta<1$, the equation $F(x)=y$ has a unique
solution by contraction, and
$\Lip(F^{-1}-\mathrm{id})\le\eta/(1-\eta)$. Finally one may start the
sum from any vertex of the given triangle. This changes the result by
a vector in $a\Gamma_0$.
\end{proof}

\subsection{Recovery from a directed edge}\label{sec:recover}
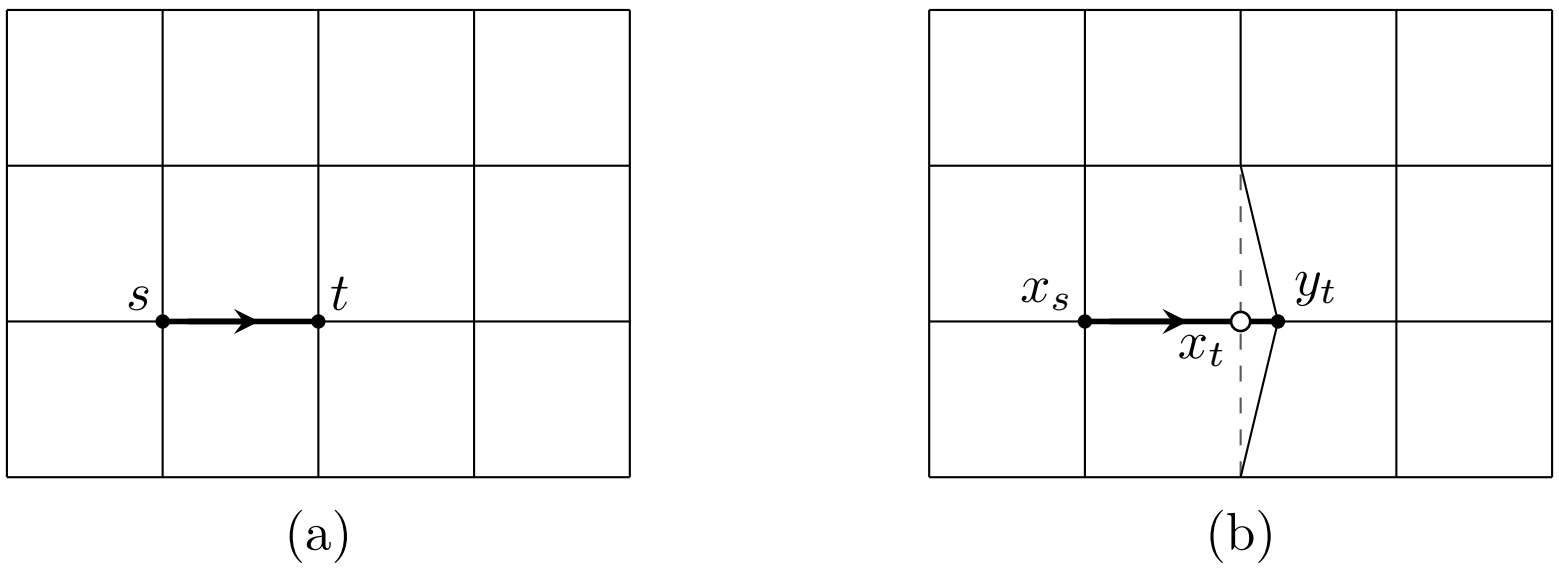
\begin{figure}[tb]
\centering
\begin{tikzpicture}[x=1.03cm,y=1.03cm,font=\small,
  marked/.style={line width=1.05pt},
  directedmark/.style={marked,->,>=stealth}]
\begin{scope}
\foreach \x in {0,...,4}{\draw[thin] (\x,0)--(\x,3);}
\foreach \y in {0,...,3}{\draw[thin] (0,\y)--(4,\y);}
\draw[marked] (1,1)--(2,1);
\draw[directedmark] (1.16,1)--(1.62,1);
\fill (1,1) circle (1.35pt) (2,1) circle (1.35pt);
\node[above left,inner sep=2pt] at (1,1) {$s$};
\node[above right,inner sep=2pt] at (2,1) {$t$};
\node at (2,-0.38) {(a)};
\end{scope}
\begin{scope}[xshift=6.1cm]
\foreach \x in {0,1,3,4}{\draw[thin] (\x,0)--(\x,3);}
\foreach \y in {0,1,2,3}{\draw[thin] (0,\y)--(4,\y);}
\draw[thin,dashed,black!65] (2,0)--(2,2);
\draw[thin] (2,0)--(2.24,1)--(2,2)--(2,3);
\draw[marked] (1,1)--(2.24,1);
\draw[directedmark] (1.16,1)--(1.66,1);
\fill (1,1) circle (1.35pt) (2.24,1) circle (1.35pt);
\draw[line width=0.5pt,fill=white] (2,1) circle (1.8pt);
\node[above left,inner sep=2pt] at (1,1) {$x_s$};
\node[below left,inner sep=2.4pt] at (2,1) {$x_t$};
\node[above right,inner sep=2.8pt] at (2.24,1) {$y_t$};
\node at (2,-0.38) {(b)};
\end{scope}
\end{tikzpicture}
\caption{A marked edge of the square grid (a) and its image (b) for
$F=\mathrm{id}$, with the displacement exaggerated. The open circle marks
the old endpoint $x_t$. The length of $[x_s,y_t]$ encodes $\T_1(x_s)$.
The auxiliary markings are omitted from the tiling}
\label{fig:edge}
\end{figure}

For each vertex $z$ of $a\PP$ put $x_z=F^{-1}(z)$. We shall join the
new vertices by straight segments. Put $b=v-u$ and let $[s,t]$ range
over the marked directed sides after scaling, so $t-s=ab$.
Leave the initial vertex $x_s$ fixed and replace $x_t$ by
\begin{equation}\label{eq:edge}
 y_t=x_s+a(1+\delta_s)b .
\end{equation}
All other vertices are unchanged (Fig.~\ref{fig:edge}). The prescribed
vector is $y_t-x_s$. The displacement $y_t-x_t$ need not be parallel
to $b$. Here $\delta_s$ is chosen in
$(\alpha,2\alpha)$ with $\alpha>0$ small. We first check that the
choice is free within this interval.

Triangulate $\PP$ periodically by diagonals. For
$\Lip(F^{-1}-\mathrm{id})<\alpha/4$, every moved vertex changes by
less than $3a\alpha |b|$. On the vertices of a scaled triangle the
differences of the displacements from the identity are therefore
$O(a\alpha)$, uniformly over the choices. Affine interpolation on
these triangles gives a map $G$ with
$\Lip(G-\mathrm{id})\le C_{\PP}\alpha$ by the finite list of shapes.
First choose $\alpha$ sufficiently small, then the approximation in
Lemma~\ref{lem:rational}. As in that lemma, $G$ is a bi-Lipschitz
homeomorphism. The strictly positive turns of all positively oriented
polygon boundaries persist by finiteness of the list. Thus after
forgetting the added diagonals the images are convex, with exactly
the original incidences.

We next show that the marked edges can be recognized from their
directed vectors alone.
Distinct directed side vectors of $\PP$ have positive minimum separation.
By decreasing $\alpha$ we ensure that any vector of the form
$a(1+\delta)b$, $\alpha<\delta<2\alpha$, came from a side of vector
$ab$. With neither endpoint moved, its projection along $b$ is at most
$a|b|(1+\alpha/4)$. Moving just its initial point shortens this
projection. Indeed, every moved point satisfies
\[
 \left\langle y_t-x_t,\frac{b}{|b|}\right\rangle
 \ge a|b|(\delta_s-\alpha/4)>0 .
\]
A side of vector $ab$ entering a marked terminal vertex has a unique
possible initial vertex. It is the marked side itself. This proves the
recognition assertion, and \eqref{eq:edge} gives $\delta_s$ exactly.

Choose $a$ so small that the image tiles have diameters less than $1/2$
and the $x_s$ have covering radius less than $1/2$. This is possible
since the $s$ form a translate of $a\Gamma_0$ and the Lipschitz
bounds are independent of $a$. Assign distinct numbers in $(\alpha,2\alpha)$ to the
distinct windows $\T_1(x_s)$, and use the corresponding number in
\eqref{eq:edge}. To see that there are only finitely many such windows,
observe that on each triangle of $\K$ one can set the image of one
vertex equal to zero. Its affine map then determines every preimage
of a marked initial vertex in that triangle. There are finitely many
candidates per triangle, and a fixed enlarged input puncture window
gives both the triangle and the required input about each candidate.

Here are details of locality. On any disk, the triangles meeting it
form a finite connected complex. Summing the increments on this complex
determines $F$ there up to one common period of the marked pattern.
Indeed, in two matching patches the increments agree on corresponding
edges. Once the patches have been aligned, the two maps differ by
one vector of $a\Gamma_0$ on the whole complex.
Consequently the pulled-back vertices, sides with their endpoints,
and marks can be read on a smaller disk. The margin needed is bounded
by a constant times $a$, since the reference tiles have bounded diameter,
$F^{-1}$ is Lipschitz and the displacements in \eqref{eq:edge} are
bounded. More explicitly, if an image polygon contains $x$, all its
vertices before moving, and the initial vertices used to move them,
are within $C a$ of $x$ for a fixed $C$. It therefore suffices to take the
triangles meeting $B_{2Ca+2}(x)$, increasing $C$ to include one full
reference tile about each candidate. By Lemma~\ref{lem:sites} the input window
of radius $2Ca+9/2$ determines this whole complex and all the
radius-one records just used. This gives the forward rule without
a global choice of origin.

Conversely, a marked initial vertex within
$1/2$ of $x$ and its whole incident sides are visible in $\Q_1(x)$.
Its side vector gives $\delta_s$ by \eqref{eq:edge}. We can thus
recover $\T_1(x_s)$ and retain precisely the input tiles containing $x$. This proves mutual local derivability.

\subsection{The translation hull}
If a rule has radius $R$, agreement on a disk of
radius $s+R$ gives agreement of the image on the concentric disk of
radius $s$, by taking the union over its points. For an output puncture
choose an input puncture within the input diameter bound. The enlarged
input window determines a finite list of candidate output punctures and
their windows of radius $s$. This proves output FLC.

Each finite window of a hull member has an exact translated copy in
the original tiling. Applying the preceding rule to successively larger
copies gives consistent image windows. They define a locally finite
tiling since every compact window is copied from a locally finite one.
The same translation which gives matching on the larger disk gives
matching on the smaller one. The resulting maps are continuous, commute
with translations, and are inverse on the dense orbits, hence everywhere.
For the geometric assertion, repeat the construction on each input
hull member. Every enlarged window needed to determine a triangle,
a marked side or its code occurs up to translation in $\T$. The
same finite lists of increments and codes therefore apply, and
the local rule gives exactly the extension just constructed. The
scale $a$ and the bounds for $G$ are uniform throughout the hull.

For a rule of radius $R$, each occurrence of a radius-$(s+R)$ input
window gives an occurrence of the corresponding radius-$s$ output
window with the same centre. Applying this observation in both
directions proves the claims about repetitivity and linear repetitivity.

\section{Eigenvalue counts and prescribed jumps}\label{sec:counts}
\subsection{The density of states per tile}\label{sec:ids}
\begin{proof}[Completion of the proof of Theorem~\ref{th:periodic}]
The correspondence of tiles gives a unitary operator intertwining the
Laplacians. It remains to compare eigenvalue counts, since the displacement
$G-\mathrm{id}$ need not be bounded.

Choose a period lattice of $a\PP$ and representatives of its $q$
tile orbits. Their translates form cells indexed by $\Z^2$. Under
the Floquet decomposition \cite{ks,sy}, each fibre is indexed by a
character $\chi$ of the lattice, a homomorphism into the unit circle.
Its functions satisfy $u(v+\gamma)=\chi(\gamma)u(v)$ for every
lattice period $\gamma$.

Define $N(E)$ for the moment by averaging the number of fibre
eigenvalues at most $E$ over normalized Haar measure on the character
torus and dividing by $q$. Equivalently, $N(E)$ is the mean diagonal entry over a cell
of the spectral projection for $(-\infty,E]$, by the Floquet transform
of the coordinate vectors. Periodicity therefore gives the same
formula for every larger period cell.

In an $m$ by $m$ square of cells the principal compression differs
from each Floquet matrix for this larger cell in only $O(m)$ rows,
since the cell indices of adjacent tiles differ by a bounded amount. By the
min--max principle, a perturbation of rank $r$ changes the eigenvalue
count by at most $r$. Averaging over the characters thus gives
\[
 \#\{\text{eigenvalues at most }E\}=qm^2 N(E)+O(m)
\]
uniformly in $E$, including the points of discontinuity.

Now take the tiles with punctures in a half-open square $W$ of side
$L\ge2$. Assign to each cell the image of its lattice point under $G$.
These images are uniformly separated and lie at bounded distance from
all punctures in their respective cells. Selecting whole cells by these
points therefore changes only $O(L)$ tiles near the boundary. By
interlacing the count changes by $O(L)$ as well. Passing from the
principal compression to the induced graph Laplacian also changes only
$O(L)$ rows.

Partition the selected indices into maximal dyadic squares in $\Z^2$.
For a square of side $m$ its dyadic parent contains an unselected
index. Hence its $m^2$
points lie within $Cm$ of the boundary of $W$, and $m=O(L)$ by the
uniform bi-Lipschitz bounds. Packing in this strip of area $O(Lm+m^2)$
gives at most $O(L/m)$ such squares. Cutting the edges between squares
and applying the preceding estimate costs $O(m)$ per square, hence
$O(L)$ per scale. There are $O(1+\log L)$ scales. The number of
punctures in $W$ is comparable to $L^2$ by uniform separation and the
bound on tile diameters. Dividing by this number, allowing for the
$O(L)$ change in the number of tiles, gives the asserted uniform error
$O(L^{-1}\log L)$ throughout the hull.
\end{proof}

For the square grid the Fourier multiplier is $4-2\cos s-2\cos t$.
Drawing the rising diagonal in each square gives the honeycomb tile
graph, with fibre eigenvalues
\[
 3\pm|1+\mathrm e^{\mathrm i s}+\mathrm e^{-\mathrm i t}|.
\]
Indeed, the neighbours of a lower-right triangle are upper-left
triangles at offsets $(0,0)$, $(1,0)$, $(0,-1)$. For almost every $s$, each
of these functions of $t$ is smooth with nonzero derivative off a
finite set. Inverse images of null sets are therefore null, first in
$t$ and then on the torus. The corresponding spectral projections
vanish. The spectra are purely absolutely continuous and equal to
$[0,8]$ and $[0,6]$, respectively.

\subsection{Prescribing the masses at 3 and 5}\label{sec:partial}
By Theorem~\ref{th:periodic} it suffices to construct periodic
triangulations. In what follows we subdivide a triangle by joining its centroid to
its three vertices. In the cubic tile graph this replaces a vertex by
a triangle, each new vertex retaining one external edge.

After one subdivision of the diagonal grid, the tile graph is the
vertex graph of the Archimedean tiling $(3.12^2)$, obtained by
truncating the honeycomb graph. The two flat bands computed by
Peyerimhoff and T\"aufer \cite[Proposition~3.6]{pt} have energies
$3$ and $5$ in our normalization, each of mass $1/6$. A partial
second subdivision lets us vary their common mass.

\begin{proof}[Proof of Theorem~\ref{th:jumps}, part 1]
Subdivide all triangles of the diagonal grid once and denote the
resulting graph by $X$. Select a rational proportion $p$ of the squares
periodically by columns. Subdivide all triangles once more except
the two along the diagonal of each selected square.
Let $B$ consist of the vertices of $X$ left unchanged and
put $A=V(X)\setminus B$. Each vertex in $B$ has one mate in $B$ and
two neighbours in $A$.

Choose a positive integer $m$ such that the selection is periodic
under $m\Z^2$. For almost every character $\chi$ of this lattice we have $\chi((m,m))\ne1$. For such a character a $\chi$-quasiperiodic
function $S$ on $A$ satisfying $S_w=\sigma S_v$ on every edge in $A$,
where $\sigma=\pm1$, must vanish. Indeed the two vertices corresponding
to the nondiagonal sides of each original triangle are adjacent and
belong to $A$. In a lower-right triangle pass from the bottom side
to the right side and cross to the next square. In its upper-left
triangle pass from the left side to the top and cross again. These
paths cover all the indicated vertices and advance by $(1,1)$ every
four edges.
After $4m$ edges the value is unchanged, whereas translation multiplies
it by $\chi((m,m))$. Every other vertex in $A$ is adjacent to such a path.

At $E=4+\sigma$ write $x_{vw}$ for the value on the child of $v\in A$
facing $w$, and $u_w$ for the value at $w\in B$. With
$S_v=\sum_{w\sim v}x_{vw}$ the eigenvalue equation reads
\[
 \sigma x_{vw}+
 \begin{cases}x_{wv},&w\in A,\\ u_w,&w\in B\end{cases}
 =-S_v .
\]
On each edge in $A$ the two equations give $S_w=\sigma S_v$, hence
$S=0$. Thus $x_{vw}=-\sigma u_w$ for $w\in B$. At a pair $w,w'$ in $B$ we obtain
$(1-\sigma)u_w+u_{w'}=0$ and the reverse equation. The determinant is
$-1$ or $3$, so the values on both vertices and on the children
facing them vanish.

Thus the eigenspace is the kernel of the map
$x\mapsto(\sum_{w\sim v}x_{vw})_{v\in A}$ on quasiperiodic edge values
in $A$ with $x_{wv}=-\sigma x_{vw}$, extended by zero elsewhere.
This map has full row rank. Indeed, grouping the inner product with a
quasiperiodic vertex function $y$ by edges gives the coefficient
$\overline y_v-\sigma\overline y_w$ of $x_{vw}$ for each edge orbit.
The products are periodic since $|\chi|=1$. Hence the adjoint kernel
satisfies the same relation as $S$ and is zero.

A period cell contains $n=2m^2$ original triangles. Thus $b=pn$
vertices of $X$ per cell lie in $B$ and $a=3n-b$ in $A$. There
are $2b$ edges between $A$ and $B$, leaving $(3a-2b)/2$ edges
within $A$. Each edge
orbit gives one free variable before the $a$ independent equations.
The final cell has $3a+b$ tiles. Averaging the fibre multiplicities gives
\[
 \nu\{3\}=\nu\{5\}=\frac{(3a-2b)/2-a}{3a+b}
                  =\frac{3(1-p)}{2(9-2p)} .
\]
For rational $h\in[0,1/6]$, the choice $p=(3-18h)/(3-4h)$ is
rational and belongs to $[0,1]$, as required.
\end{proof}

\subsection{Repeated subdivision}
Subdividing every triangle replaces the tile graph by the line graph
of its subdivision graph, also called the para-line graph.
For an infinite connected cubic graph, the spectral mapping theorem
of Shirai \cite[Theorem~1.8]{shirai}, after multiplication of the
normalized energies by three, gives the two inverse branches of
$P$ and the eigenvalues $3$ and $5$ of infinite multiplicity.
Zhang, Chen and Chen \cite{zhang} treat the finite regular case
and its iteration. For conical subdivisions in dimension two,
J.~M\"arte (\emph{Universal limit theorem for spectra of iterated
inclusion-uniform subdivisions}, \href{https://arxiv.org/abs/2212.03006}{arXiv:2212.03006},
Theorem~4.1) obtains the same inverse images and weights
$1/(6\cdot3^j)$ in the limiting distribution. Here we determine
the full measure and the isolated spectral points at each finite
stage.

\begin{proof}[Proof of Theorem~\ref{th:jumps}, part 2]
Start with the diagonal grid and subdivide all triangles at each step.
Fix a Floquet fibre. Let $D$ be the unsigned vertex-edge incidence
operator of the old graph on this fibre, and $B$ that of the graph
obtained by inserting a vertex in each edge. The edges of the latter
graph correspond to the new tiles. Both operators sum incident edge
values at each vertex on the infinite graph, using $\chi$-quasiperiodic
functions. The incidence identities thus hold on each fibre with the
character factors on edges crossing a cell boundary. For the old and
new Laplacians $L,L'$ they give
\[
 DD^*=6I-L,\ L'=5I-B^*B,\ BB^*=\begin{pmatrix}3I&D\\D^*&2I\end{pmatrix}.
\]
For $\ell$ old tiles per cell, $B$ has $5\ell/2$ rows and $3\ell$ columns.
Thus $L'$ has the eigenvalues of $5I-BB^*$ and $\ell/2$ further copies
of $5$. A singular value decomposition of $D$ gives $\ell/2$ copies of
$3$ and, for each old eigenvalue $\lambda$, a block with diagonal
$2,3$ and off-diagonal entries $-\sqrt{6-\lambda}$. Its eigenvalues
are the two roots $f_\pm(\lambda)=(5\pm\sqrt{25-4\lambda})/2$
of $P(E)=\lambda$. Write $\nu_j$ for the density of states measure
after $j$ subdivisions. Averaging over the fibres gives
\[
 \nu_{j+1}=\tfrac16(\delta_3+\delta_5)
           +\tfrac13\bigl((f_-)_*\nu_j+(f_+)_*\nu_j\bigr),
\]
where the star denotes image measure and $\delta_t$ is unit mass at $t$.

The branches map $[0,6]$ bijectively onto the disjoint intervals
$[0,2]$ and $[3,5]$. Both preserve absolute continuity since their
inverse $P$ is Lipschitz there. The initial measure is absolutely
continuous by the honeycomb calculation in Sect.~\ref{sec:ids}. Distinct generations of inverse images
are disjoint, since $3$ maps to $6$ and then to negative values, while
$5$ maps to the fixed point $0$. Thus after $n$ steps the atoms of
generation $j<n$ number $2^{j+1}$ and have mass $1/(6\cdot3^j)$ each.
This gives $2(2^n-1)$ atoms in all. The absolutely continuous part
has mass $(2/3)^n$.

The support of the measure is the spectrum, since a spectral projection
with zero trace per cell vanishes by periodicity. The initial support is
$[0,6]$. The lower branch keeps $0$ a limit point, so $5=f_+(0)$ is
never isolated. At the first step $3=f_+(6)$ is also a limit point.
At each subsequent step the previous support lies in $[0,5]$ and
$f_+(5)>3$, so the new atom at $3$ is isolated. The two branch images
are separated and no old atom maps to $3$ or $5$. Hence an old atom
is isolated if and only if its image under either branch is isolated.
Consequently the isolated atoms are precisely the preimages of $3$
of orders $j<n-1$.
\end{proof}

\section{Support of an eigenfunction and algebraic degree}
\label{sec:width}
In Theorem~\ref{th:jumps} the tiling varies with the number of jumps.
We now fix a tiling and ask how small the support of an eigenfunction
can be. The unique continuation theorem of Klassert, Lenz, Peyerimhoff
and Stollmann \cite{klps} assumes nonpositive corner curvature.
That hypothesis already fails in Fig.~\ref{fig:eight}. The three
tiles $1,3,6$ meeting at $C$ give a triangular face in the tile graph,
whose corner at tile $1$ has curvature $1/3+1/3-1/2>0$.
When the vertex curvature tends to $-\infty$ at infinity,
Bonnefont, Gol\'enia and Keller \cite[Theorem~1.9]{bgk} prove
that the space spanned by compactly supported eigenfunctions
is finite dimensional.

Our bound involves the algebraic degree of the eigenvalue and
requires no curvature hypothesis. A rank comparison transfers the
local equations to a negative energy, where we can count sign
components by a planar argument related to that of Bou-Rabee,
Cooperman and Ganguly \cite{bcg} for harmonic functions.

Choose an arbitrary interior puncture in each tile and identify a
support with its set of punctures. In any fixed orthonormal coordinate
system let $W_R(o)$ be the closed square of half-side $R$ centred at $o$.

\begin{theorem}\label{th:degree}
Let the tiling be locally finite and face to face, with convex
polygonal tiles of diameter at most one. Let $u$ be a nonzero finitely
supported eigenfunction of its tile Laplacian, with support $S$ and
eigenvalue $E$. Then $E$ is an algebraic integer. Writing
$d_E=[\mathbb Q(E):\mathbb Q]$, we have, for every $o\in S$ and $R\ge1$,
\begin{equation}\label{eq:density}
 \#(S\cap W_R(o))\ \ge\ 10^{-4}\min\{d_E,R^2\}.
\end{equation}
The constant is independent of the tiling, the punctures and the
orientation of the square.
\end{theorem}

\begin{proof}
The principal compression to $S$ has integer entries, so $E$ is
an algebraic integer. Translate $o$ to the origin, abbreviate
$W_r(0)$ to $W_r$ and put $s=\#(S\cap W_R)$. If $s\ge d_E$ the
bound is immediate, and for $1\le R<100$ the central point suffices.
Assume henceforth that $s<d_E$ and $R\ge100$.
Choose $r\in[R/2,R]$ such that the number $b$ of points of $S$
in $W_r\setminus W_{r-5}$ satisfies $b\le 10s/R$. Such an $r$ exists
by averaging, since each point contributes on a set of radii of
length at most five.

Use variables only at $S\cap W_r$, set all other values to zero, and
impose the eigenvalue equation at all punctures in $W_{r-2}$,
including those outside $S$. Call the resulting rectangular matrix
$\mathbf A(t)$, with $t$ in place of the energy. Since neighbouring
punctures are at distance at most two, the restriction of $u$ solves
this system at $E$, with nonzero central entry. Adjoining the row that
extracts the central entry therefore increases the rank at $E$ by one.
Every minor of either matrix is an integer polynomial of degree at most
$s<d_E$. Thus both ranks at $E$ equal their ranks over $\mathbb Q(t)$.
Outside a finite set of real $t$ the same rank increase holds. Choose
such a $t<0$ and a real solution with nonzero central value.

Call a tile active if this new value is nonzero. Let $p$ be the total
number of connected components of the positive and negative tiles,
taken separately. Each component reaches $W_r\setminus W_{r-2}$.
Indeed, if a positive component were contained in $W_{r-2}$,
at its maximum $M_0>0$ the sum of the neighbouring values would
be at most $\deg(v)M_0$ at a maximizing vertex $v$. The equation
makes this sum $(\deg(v)-t)M_0>\deg(v)M_0$. Apply this to the negative of the
solution for a negative component. Hence $p\le b$.

After a reflection or an interchange of the axes, a path of active
tiles runs from the central tile to a tile with puncture of first
coordinate greater than $r-2$. The union along the path is connected.
Choose $M=\lfloor(r-8)/4\rfloor$ vertical lines with first coordinates
in $(2,r-3)$ at mutual distances greater than three. Perturb them to
avoid vertices. Each meets the interior of an active tile. Discard
the lines meeting an active tile with puncture in
$W_r\setminus W_{r-5}$. At most $b$ lines are lost, by the diameter
bound. Write $m$ for the number left.

Take a horizontal segment above $W_{r+4}$ meeting all remaining lines,
avoiding vertices and with intersections in tile interiors. Its tiles
form a connected chain of zeros. Descend each line to its first active
tile. The preceding tile is zero and has puncture in $W_{r-3}$,
since that active tile has puncture in $W_{r-5}$. Its equation holds.
It therefore has neighbours of both signs. These $m$ last zero tiles
are distinct. None meets the horizontal segment or any of the other
vertical lines.

The horizontal chain and all descending chains up to but excluding
the last zero tiles form a connected set of zero tiles. Contract this
set to one vertex, and contract each sign component separately. The
tile graph is planar, as one sees by drawing arcs inside tiles from
punctures to side midpoints. From each last zero tile retain one edge
to the contracted zero set and one to a component of each sign.
This gives a simple bipartite planar graph with $m+p+1$ vertices
and $3m$ edges, allowing isolated vertices. If $m>0$, Euler's inequality
gives $3m\le2(m+p+1)-4$. In all cases $m\le2p$. Consequently
\[
 R/8-3\le M\le m+b\le3b\le30s/R.
\]
Thus $s\ge R^2/240-R/10\ge 10^{-4}R^2$ for $R\ge100$, proving
\eqref{eq:density}.
\end{proof}

\begin{corollary}\label{cor:strip}
Suppose in addition that each tile contains a disk of radius
$\rho>0$. For fixed $W$ there are only finitely many energies admitting
a nonzero finitely supported eigenfunction whose support lies in
some strip of width $W$. In fact $d_E\le C_\rho(1+W)^2$ and the
finite set of possible energies can be chosen independently of the
tiling under these bounds.
\end{corollary}
\begin{proof}
Let $S$ be the puncture support of the given eigenfunction and fix
$o\in S$. Choose an open disk of radius $\rho$ in each tile represented
in $S\cap W_R(o)$. These disks are disjoint and lie in the unit
neighbourhood of the intersection of the strip with $W_R(o)$. This
neighbourhood has area at most $C R(1+W)$ for an absolute constant $C$,
since its projections parallel and perpendicular to the strip have
lengths at most $2\sqrt{2}R+2$ and $W+2$. With $R=\sqrt{d_E}$,
\eqref{eq:density} gives
$10^{-4}\pi\rho^2d_E\le C\sqrt{d_E}(1+W)$, proving the degree bound.
Packing also bounds the degree of every vertex by a number $D_\rho$
since neighbouring tiles lie in a fixed disk. All conjugates of $E$
are eigenvalues of the same integer principal compression, hence
belong to $[0,2D_\rho]$. The elementary symmetric functions of these
conjugates bound the integer coefficients of the monic minimal
polynomial. Only finitely many such polynomials are possible.
\end{proof}

The inradius condition holds for convex tilings of FLC.
Whenever jumps are detected by compactly supported eigenfunctions
\cite{kls,lv}, infinitely many distinct jumps on such a fixed tiling
would therefore require supports of unbounded width. This remains
true even if the strip direction is chosen separately for each support.

\section*{Statements and Declarations}
\noindent\textbf{Funding.} This work was supported by the National Natural Science Foundation of China (No.~12471176).

\smallskip\noindent\textbf{Competing interests.} The authors declare
that they have no competing interests.

\smallskip\noindent\textbf{Author contributions.} Both authors
contributed equally to this work.

\smallskip\noindent\textbf{Data availability.} All coordinates and
incidence relations used in the proofs are given in the article.
No external data set is required.

\smallskip\noindent\textbf{Declaration of AI use.} During the preparation of this work, the authors used ChatGPT (OpenAI) for editorial revision, reference checking, and supplementary checks. The authors reviewed and edited the output as needed and take full responsibility for the final manuscript.

\end{document}